\RequirePackage{etoolbox}
\documentclass[numbers,compress]{vmsta2}
\volume{0}
\issue{0}
\pubyear{2026}
\articletype{research-article}
\usepackage{microtype}
\makeatletter
\expandafter\patchcmd\csname ead code\endcsname
  {\href{#2}}{\href{mailto:#2}}
  {}{\PackageError{bessel-preprint}{Email link patch failed}{Check the installed vmsta2 class.}}
\def\print@volume{Preprint}
\let\print@doi\@empty
\let\put@showframe@box\@empty
\def\preprint@statement{Preprint}
\let\copyright@statement\preprint@statement
\let\copyright@line\@empty
\let\credit@line\@empty
\let\pdfmeta@subject\preprint@statement
\makeatother
\newtheorem{theorem}{Theorem}[section]
\newtheorem{lemma}[theorem]{Lemma}
\newtheorem{proposition}[theorem]{Proposition}
\newtheorem{corollary}[theorem]{Corollary}
\theoremstyle{definition}
\newtheorem{remark}[theorem]{Remark}
\numberwithin{equation}{section}
\newcommand{\N}{\mathbb N}
\newcommand{\C}{\mathbb C}
\newcommand{\Pp}{\mathbb P}
\newcommand{\Ee}{\mathbb E}
\newcommand{\dd}{\,d}
\newcommand{\NN}{\mathcal N}
\newcommand{\ind}{\mathbf 1}
\allowdisplaybreaks
\hypersetup{pdftitle={Bessel hitting-time tails: all-order expansions and critical crossover},pdfauthor={Shumpei Chiba},pdfsubject={Preprint},pdfkeywords={Bessel process, hitting time, uniform asymptotics, critical crossover}}
\begin{document}
\begin{frontmatter}
\pretitle{Research Article}
\title{Bessel hitting-time tails: all-order expansions and critical crossover}
\runtitle{Bessel hitting-time tails and critical crossover}
\begin{aug}
\author{\inits{S.}\fnms{Shumpei}~\snm{Chiba}\thanksref{cor1}\ead[label=e1]{chiba.sn121.math@gmail.com}\orcid{0009-0006-5335-4576}}
\thankstext[type=corresp,id=cor1]{Corresponding author. ORCID: \href{https://orcid.org/0009-0006-5335-4576}{0009-0006-5335-4576}.}
\runauthor{S. Chiba}
\end{aug}
\begin{abstract}
For a Bessel process with index $\nu\ge0$ and dimension parameter $2\nu+2$, let $\tau$ denote the first hitting time of a positive level below the starting point. We study the asymptotic behavior of the tail probability $\mathbb P(t<\tau<\infty)$ as $t\to\infty$ and determine the general structure of its finite-order expansions for fixed indices. For positive noninteger indices, we derive expansions to arbitrary finite order from a holomorphic kernel in two variables, extending previous third-order analyses. The kernel identifies all possible exponents $k\nu+j$, where $k\ge1$ and $j\ge0$ are integers, and gives a common formula for every coefficient. For positive integer indices and index zero, a common integral representation yields self-contained derivations of known expansions. We further establish a crossover expansion to arbitrary finite order in $\nu$ as $\nu\downarrow0$ and $t\to\infty$, uniformly when $\nu\log t$ remains in any fixed compact subset of $(0,\infty)$. If this product converges to $\lambda>0$, the probability of eventual hitting conditional on no hit by time $t$ converges to $e^{-\lambda}$.
\end{abstract}
\end{frontmatter}

\section{Introduction}

Let $R^{(\nu)}$ be the Bessel process with index $\nu\in\mathbb R$ and generator $\mathcal L_\nu=\frac12\frac{d^2}{dr^2}+\frac{2\nu+1}{2r}\frac d{dr}$. The dimension parameter is $d=2\nu+2$, so integer dimensions correspond to integer or half-integer indices. For $a,b>0$, let $\tau_{a,b}^{(\nu)}$ denote its first hitting time of $b$ when started at $a$. We study the long-time asymptotics of $\Pp_a^{(\nu)}(t<\tau_{a,b}^{(\nu)}<\infty)$ in the case $0<b<a$.

When the starting point lies below the target, $0<a<b$, an eigenfunction expansion gives exponential tail decay for $\nu\ge0$ \cite{HM13}. See Kent \cite{Kent80} for eigenvalue expansions of diffusion hitting times. For $0<b<a$, the natural boundary at infinity makes explicit representations of the hitting distribution more difficult to obtain. Consequently, both distributional representations and long-time asymptotics have been studied extensively.

Throughout, fix $0<b<a$ and set
\begin{equation}\label{eq:notation}
 \begin{gathered}
 T_\nu(t)=\Pp_a^{(\nu)}(t<\tau_{a,b}^{(\nu)}<\infty),\qquad c=\frac ab>1,\\
 \rho=\frac{t}{2b^2},\qquad M=\log(4\rho)-\gamma,\qquad \Lambda=\nu M,
 \end{gathered}
\end{equation}
where $\gamma$ is Euler's constant. The index $\nu=0$ is critical: hitting is almost sure for $\nu\le0$, whereas the probability of never hitting is $1-c^{-2\nu}>0$ for $\nu>0$. Thus $T_\nu$ records late but eventual hitting. For $\mu>0$, the index-reversal identity
\begin{equation}\label{eq:inversion}
 \Pp_a^{(-\mu)}(\tau_{a,b}^{(-\mu)}\in ds)
   =c^{2\mu}\Pp_a^{(\mu)}(\tau_{a,b}^{(\mu)}\in ds),
 \qquad T_{-\mu}(t)=c^{2\mu}T_\mu(t)
\end{equation}
holds \cite[Section 2]{HKS21}. Indeed, it follows from the standard Laplace transform formula
\begin{equation}\label{eq:laplace-hitting}
 \Ee_a^{(\nu)}[e^{-s\tau_{a,b}^{(\nu)}};\tau_{a,b}^{(\nu)}<\infty]
 =c^{-\nu}\frac{K_\nu(a\sqrt{2s})}{K_\nu(b\sqrt{2s})},\qquad s>0,
\end{equation}
and $K_{-\mu}=K_\mu$. Thus negative indices follow from nonnegative ones, and we henceforth assume $\nu\ge0$.

Hamana and Matsumoto obtained explicit distributional and density representations and tail asymptotics \cite{HM12,HM13,HM14}. Hariya \cite{Hariya15} derived leading asymptotics by weak convergence and also estimated the remainder. Uchiyama \cite{Uchiyama15} established density asymptotics uniform in the starting point. In his master's thesis \cite{Chiba17}, the author obtained the first two terms of the tail and density expansions for $\nu\ge0$ and tail expansions to arbitrary finite order for positive half-integer indices. Hamana and Matsumoto \cite{HM18} also obtained explicit second-order tail asymptotics. Hamana, Kaikura, and Shinozaki \cite{HKS21}, hereafter HKS, obtained the first three tail terms for positive indices. Hamana \cite{Hamana25} obtained expansions to arbitrary finite order in integer dimensions, that is, for integer or half-integer $\nu$, including expansions in powers of $1/\log\rho$ for $\nu=0$.

Our main contributions are twofold. First, we determine the general structure of finite-order tail expansions for fixed positive noninteger indices. We extend the third-order analysis of HKS to arbitrary finite order using a holomorphic kernel in two variables. Our noninteger-index result includes rational indices and gives a unified explanation of the vanishing of certain coefficients, including at the indices treated as special values in HKS. Second, we establish an arbitrary-order uniform crossover expansion in the joint limit of vanishing positive index and increasing time, which is not covered by fixed-index estimates.

For each fixed index $\nu\ge0$, the arbitrary-order tail expansions are based on the following integral representation, proved in the author's master's thesis \cite[Theorem 3.7]{Chiba17}:
\begin{equation}\label{eq:intro-integral}
 T_\nu(t)=\frac{c^{-\nu}}\pi\int_0^\infty
 L_{\nu,c}(\sqrt{x})e^{-\rho x}\frac{dx}{x},\qquad t>0.
\end{equation}
Here $L_{\nu,c}$ is defined in \eqref{eq:L} in terms of the Bessel functions $J_\nu$ and $Y_\nu$.
This representation also underlies the three-term tail expansions of HKS \cite[(3.9)]{HKS21} and Hamana's expansions to arbitrary finite order in integer dimensions \cite[(4.1), (5.18)]{Hamana25}.
For noninteger indices, our result is the finite expansion
\begin{equation}\label{eq:intro-fixed}
 T_\nu(t)=\sum_{\substack{k\ge1,\ j\ge0\\k\nu+j<\sigma}}
 C_{k,j}(\nu,c)\rho^{-(k\nu+j)}+O(\rho^{-\sigma}),
\end{equation}
for every $\sigma>0$. The coefficients do not depend on $\sigma$, and the remainder estimate is uniform in $\nu$ on compact subsets of $(0,\infty)\setminus\N$ (Theorem \ref{th:nonint}). Moreover, the coefficients $C_{k,j}(\nu,c)$ contain the factor $\sin(k\pi\nu)$, which identifies coefficients that vanish at rational indices.

For positive integer indices $\nu=m$, Theorem \ref{th:int} gives finite expansions in $\rho^{-(m+n)}Q_{m,n}(\log\rho)$ with explicit coefficient polynomials. The degree of $Q_{m,n}$ is at most $\lfloor n/m\rfloor$. For $\nu=0$, Theorem \ref{th:zero} gives
\[
 T_0(t)=2\log c\left\{\frac1M-\frac{\zeta(2)}{M^3}
                   -\frac{2\zeta(3)}{M^4}+\cdots\right\},
\]
to any finite order, together with an entire generating function for all coefficients; here $\zeta$ is the Riemann zeta function. These recover Hamana's general expansions \cite{Hamana25}, with coefficientwise agreement at every order established in Sections \ref{subsec:integer-comparison}--\ref{subsec:zero-comparison}. At index zero, a generating-function identity also identifies a discrepancy in the fourth coefficient displayed in \cite[Remark 5.9]{Hamana25}.

The second contribution concerns the singular limit $\nu\downarrow0$. On the scale $\nu\log\rho=O(1)$, the factors $\rho^{-k\nu}$ remain of constant order for each fixed $k$. This suggests a crossover scale on which these terms are treated together. Using the shifted logarithmic time $M$ and $\Lambda=\nu M$, we prove
\begin{equation}\label{eq:intro-cross}
 \frac{T_\nu(t)}{1-c^{-2\nu}}
  =\sum_{n=0}^N\nu^nF_n(\Lambda)+O_{N,K}(\nu^{N+1}),
 \qquad \nu\downarrow0,\quad\Lambda\in K,
\end{equation}
for every integer $N\ge0$ and compact set $K\subset(0,\infty)$ (Theorem \ref{th:cross}). The normalization compares late hitting with never hitting. The coefficient functions are $F_n(\lambda)=\sum_{k\ge1}P_n(k)e^{-k\lambda}$, with $F_0(\lambda)=(e^\lambda-1)^{-1}$; the polynomials $P_n$ are defined in Section \ref{sec:cross}. Consequently, as $\nu\downarrow0$ and $\Lambda\to\lambda\in(0,\infty)$, the probability of eventual hitting conditional on no hit by time $t$ tends to $e^{-\lambda}$ (Corollary \ref{cor:cross}).

Section \ref{sec:kernel} proves the tail integral representation \eqref{eq:intro-integral} and a global kernel bound. Sections \ref{sec:nonint}--\ref{sec:zero} treat the three fixed-index cases. Section \ref{sec:cross} proves the crossover expansion, and Section \ref{sec:examples} computes coefficients and compares them with existing results. Throughout, $\N=\{1,2,\ldots\}$. The notation $[x^j]f$ denotes the coefficient of $x^j$ in the Taylor expansion of $f$ at zero. Unless stated otherwise, constants may depend on the fixed $a,b$.

\section{Integral representation and a global kernel bound}\label{sec:kernel}

For $\nu\ge0$, $c>1$, and $z>0$, define
\begin{equation}\label{eq:L}
 L_{\nu,c}(z)=
 \frac{J_\nu(z)Y_\nu(cz)-J_\nu(cz)Y_\nu(z)}
      {J_\nu(z)^2+Y_\nu(z)^2}.
\end{equation}
With the Bessel notation of \cite{DLMF}, we recall the representation proved in the author's master's thesis \cite[Theorem 3.7]{Chiba17}, valid for every $\nu\ge0$:
\begin{equation}\label{eq:integral}
 T_\nu(t)=\frac{c^{-\nu}}\pi\int_0^\infty
 L_{\nu,c}(\sqrt{x})e^{-\rho x}\frac{dx}{x},\qquad t>0.
\end{equation}
For $\nu>0$, see also HKS \cite[(3.9)]{HKS21}. For completeness, we derive it from Ismail's Stieltjes-type representation \cite[(2.3)]{Ismail77}:
\begin{equation}\label{eq:ismail}
 \frac{K_\nu(c\sqrt z)}{zK_\nu(\sqrt z)}
 =\frac{c^{-\nu}}z-\frac1\pi
     \int_0^\infty\frac{L_{\nu,c}(\sqrt x)}{x(z+x)}\dd x,
 \qquad z>0.
\end{equation}
The integral is absolutely convergent: its kernel satisfies
$L_{\nu,c}(\sqrt x)=O(x^\nu)$ for $\nu>0$ and
$L_{0,c}(\sqrt x)=O((\log x)^{-2})$ at zero, and is $O(1)$ at infinity.
The hitting-time Laplace transform \eqref{eq:laplace-hitting} gives
\begin{equation}\label{eq:laplace-tail}
 \int_0^\infty e^{-st}T_\nu(t)\dd t
 =\frac1s\left\{c^{-2\nu}
 -c^{-\nu}\frac{K_\nu(a\sqrt{2s})}{K_\nu(b\sqrt{2s})}\right\}.
\end{equation}
Substitute $z=2b^2s$ in \eqref{eq:ismail}. Fubini's theorem applies because
\begin{equation}\label{eq:ismail-abs}
 \int_0^\infty\!\int_0^\infty e^{-st-tx/(2b^2)}
 \frac{|L_{\nu,c}(\sqrt x)|}{x}\dd x\dd t
 =2b^2\int_0^\infty\frac{|L_{\nu,c}(\sqrt x)|}{x(2b^2s+x)}\dd x<\infty.
\end{equation}
Thus the two sides of \eqref{eq:integral} have the same Laplace transform.
Both sides are continuous for $t>0$. (For the right-hand side, this follows from the above bounds on $|L_{\nu,c}(\sqrt x)|$ and the dominated convergence theorem.) Uniqueness proves \eqref{eq:integral}.

\begin{lemma}\label{lem:bound}

For all $\nu\ge0$, $z>0$, and $c>1$,
\begin{equation}\label{eq:bound}
 |L_{\nu,c}(z)|<1.
\end{equation}
Consequently, for every $x_0>0$ and $\rho>0$,
\begin{equation}\label{eq:outer}
 \left|\frac{c^{-\nu}}\pi\int_{x_0}^\infty
 L_{\nu,c}(\sqrt x)e^{-\rho x}\frac{dx}{x}\right|
 \le\frac{e^{-\rho x_0}}{\pi\rho x_0}.
\end{equation}

\end{lemma}
\begin{proof}
Nicholson's formula \cite[10.9.30]{DLMF} gives
\[
 \mathcal D_\nu(z):=J_\nu(z)^2+Y_\nu(z)^2
 =\frac8{\pi^2}\int_0^\infty\cosh(2\nu s)K_0(2z\sinh s)\dd s.
\]
The estimates $K_0(r)=O(|\log r|)$ as $r\downarrow0$ and
$K_0(r)=O(r^{-1/2}e^{-r})$ as $r\to\infty$ \cite[10.30.3, 10.40.2]{DLMF}
imply that the integrand is integrable. Since
$K_0(r)=\int_0^\infty e^{-r\cosh u}\dd u$ is positive and strictly decreasing,
$0<\mathcal D_\nu(cz)<\mathcal D_\nu(z)$. Cauchy--Schwarz in \eqref{eq:L}
therefore gives $|L_{\nu,c}(z)|\le\sqrt{\mathcal D_\nu(cz)/\mathcal D_\nu(z)}<1$.
Finally, $c^{-\nu}\le1$ and $x^{-1}\le x_0^{-1}$ give \eqref{eq:outer}.
\end{proof}

\section{Tail expansions for noninteger indices}\label{sec:nonint}

\subsection{Holomorphic representation and coefficients}

The reciprocal gamma function $1/\Gamma$ is entire, with zeros $0,-1,-2,\ldots$. We use the reflection formula \cite[5.5.3]{DLMF} in the form
\begin{equation}\label{eq:reflection}
 \frac{\sin(\pi s)}\pi\Gamma(s)=\frac1{\Gamma(1-s)},\qquad s>0.
\end{equation}
At positive integer $s$, the right-hand side is interpreted as the value of the entire function $1/\Gamma$.

For $(x,\nu)\in\C^2$, define
\begin{equation}\label{eq:Apm}
 A_\pm(x,\nu)=2^{\mp\nu}\sum_{j=0}^\infty
       \frac{(-1)^jx^j}{4^jj!\Gamma(j+1\pm\nu)},
 \qquad 2^{\mp\nu}=e^{\mp\nu\log2}.
\end{equation}
These functions are jointly holomorphic on $\C^2$. Writing $a_j^\pm(x,\nu)$ for the entire summands and setting $M_j^\pm:=\sup_{|x|\le R,\,|\nu|\le B}|a_j^\pm(x,\nu)|$ for arbitrary $R,B>0$, we have
\[
 M_{j+1}^\pm\le\frac{R}{4(j+1)(j+1-B)}M_j^\pm\qquad(j+1>B).
\] Thus the series converge locally uniformly. For real $x>0$,
\begin{equation}\label{eq:Jpm}
 J_{\pm\nu}(\sqrt{x})=x^{\pm\nu/2}A_\pm(x,\nu),\qquad
 A_\pm(0,\nu)=\frac{2^{\mp\nu}}{\Gamma(1\pm\nu)}.
\end{equation}
Fix a nonempty compact set $I\subset(0,\infty)\setminus\N$. The zeros of $1/\Gamma$ imply $A_-(0,\nu)\ne0$ for $\nu\in I$, hence $d_0:=\min_{\nu\in I}|A_-(0,\nu)|>0$. Uniform continuity of $A_-$ on $\{|x|\le1\}\times I$ gives a $\delta\in(0,1)$ such that $|A_-(x,\nu)-A_-(0,\nu)|\le d_0/2$ for $|x|\le\delta$, $\nu\in I$. Choose $r>0$ with $c^2r\le\delta$ and set $d=d_0/2$. Then $|A_-(x,\nu)|\ge d$ and $|A_-(c^2x,\nu)|\ge d$ for $|x|\le r$, $\nu\in I$. Therefore, the functions
\begin{equation}\label{eq:RSQ}
 \begin{split}
 R_\nu(x)&=\frac{A_+(x,\nu)}{A_-(x,\nu)},\qquad
 S_{\nu,c}(x)=\frac{A_-(c^2x,\nu)}{A_-(x,\nu)},\\
 Q_{\nu,c}(x)&=c^{2\nu}R_\nu(c^2x)-R_\nu(x),
 \end{split}
\end{equation}
are jointly holomorphic in $(x,\nu)$ on an open neighborhood of $\{|x|\le r\}\times I$.
\begin{lemma}\label{lem:H}

There exist $r,s>0$, independent of $\nu\in I$, such that, for each $\nu\in I$, the function of two independent complex variables $(x,u)$
\begin{equation}\label{eq:H}
 H_{\nu,c}(x,u)=\frac{c^{-2\nu}\sin(\pi\nu)}\pi S_{\nu,c}(x)
 \frac{uQ_{\nu,c}(x)}{1-2uR_\nu(x)\cos(\pi\nu)+u^2R_\nu(x)^2},
\end{equation}
is holomorphic on $|x|<r$, $|u|<s$. Moreover, there is an $x_*>0$, independent of $\nu\in I$, such that for $0<x\le x_*$,
\begin{equation}\label{eq:Hkernel}
 \frac{c^{-\nu}}\pi L_{\nu,c}(\sqrt{x})=H_{\nu,c}(x,x^\nu).
\end{equation}
Denote the Taylor coefficients by $B_{k,j}(\nu,c)$, so that
\begin{equation}\label{eq:B}
 H_{\nu,c}(x,u)=\sum_{k\ge1}\sum_{j\ge0}B_{k,j}(\nu,c)u^kx^j,
\end{equation}
and these coefficients are given by the following formula, where $[x^j]f$ denotes the coefficient of $x^j$ in the Taylor expansion of $f$ at zero:
\begin{equation}\label{eq:Bexplicit}
 B_{k,j}(\nu,c)=\frac{c^{-2\nu}}\pi\sin(k\pi\nu)
 [x^j]\{S_{\nu,c}(x)Q_{\nu,c}(x)R_\nu(x)^{k-1}\}.
\end{equation}
\end{lemma}
\begin{proof}

Since $R_\nu(x)$ is continuous on the compact set $\{|x|\le r\}\times I$, we have $M_R:=\sup_{\nu\in I,\,|x|\le r}|R_\nu(x)|<\infty$. Choose $s>0$ with $sM_R\le1/5$. For the last denominator in \eqref{eq:H},
\[
 |1-2uR_\nu(x)\cos(\pi\nu)+u^2R_\nu(x)^2|
 \ge1-(2sM_R+s^2M_R^2)>\frac12,
\]
which proves holomorphy in $(x,u)$.

For noninteger $\nu$, substitute $Y_\nu=(\cos(\pi\nu)J_\nu-J_{-\nu})/\sin(\pi\nu)$ into \eqref{eq:L}. With $r_\nu(z)=J_\nu(z)/J_{-\nu}(z)$, direct algebra gives
\begin{equation}\label{eq:ratioidentity}
 L_{\nu,c}(z)=\sin(\pi\nu)\frac{J_{-\nu}(cz)}{J_{-\nu}(z)}
 \frac{r_\nu(cz)-r_\nu(z)}{1-2r_\nu(z)\cos(\pi\nu)+r_\nu(z)^2}.
\end{equation}
Substituting \eqref{eq:Jpm} and using \eqref{eq:RSQ} yields \eqref{eq:Hkernel}. Choose $0<x_*<\min\{1,r,s^{1/\min I}\}$. Then $x<r$ and $x^\nu\le x^{\min I}<s$ for $0<x\le x_*$ and all $\nu\in I$, so $(x,x^\nu)$ lies in the holomorphic domain.

For real $\theta$ and $|q|<1$, subtract the two geometric series $(1-qe^{\pm i\theta})^{-1}=\sum_{n\ge0}q^ne^{\pm in\theta}$ and divide by $2i$ to obtain
\begin{equation}\label{eq:poisson}
 \frac{q\sin\theta}{1-2q\cos\theta+q^2}
       =\sum_{k=1}^\infty q^k\sin(k\theta).
\end{equation}
Apply this to \eqref{eq:H} with $q=uR_\nu(x)$ and $\theta=\pi\nu$ to obtain
\[
 H_{\nu,c}(x,u)=\frac{c^{-2\nu}}\pi S_{\nu,c}(x)Q_{\nu,c}(x)
       \sum_{k=1}^\infty\sin(k\pi\nu)u^kR_\nu(x)^{k-1}.
\]
Comparison of the coefficients of $x^j$ proves \eqref{eq:Bexplicit}.
\end{proof}

\subsection{Uniform expansions to finite order}
\begin{theorem}\label{th:nonint}

Let $I\subset(0,\infty)\setminus\N$ be nonempty and compact, and let $\sigma>0$. There exist $C_{I,\sigma},\rho_{I,\sigma}>0$ such that, for all $\rho\ge\rho_{I,\sigma}$,
\begin{equation}\label{eq:nonint}
 \sup_{\nu\in I}\left|T_\nu(t)-\sum_{\substack{k\ge1,\ j\ge0\\k\nu+j<\sigma}}
 C_{k,j}(\nu,c)\rho^{-k\nu-j}\right|
 \le C_{I,\sigma}\rho^{-\sigma}.
\end{equation}
Here $C_{k,j}(\nu,c)=\Gamma(k\nu+j)B_{k,j}(\nu,c)$.
\end{theorem}
\begin{proof}
Set $f_\nu(x)=c^{-\nu}L_{\nu,c}(\sqrt x)/\pi$ and $\nu_-=\min I>0$.
On a closed polydisc inside the domain of Lemma \ref{lem:H}, continuity
in $\nu$, compactness, and Cauchy's estimates give
\begin{equation}\label{eq:H-uniform}
 M_H:=\sup_{\substack{\nu\in I\\|x|\le r_1,\ |u|\le s_1}}
 |H_{\nu,c}(x,u)|<\infty,\qquad
 |B_{k,j}(\nu,c)|\le M_Hr_1^{-j}s_1^{-k}.
\end{equation}
Choose
\begin{equation}\label{eq:x0-nonint}
 0<x_0<1,\quad x_0\le x_*,\qquad
 x_0/r_1\le1/2,\quad x_0^{\nu_-}/s_1\le1/2.
\end{equation}
Then $f_\nu(x)=\sum_{k,j}B_{k,j}x^{k\nu+j}$ on $(0,x_0]$, and
$|f_\nu(x)|\le\sum_{k,j}|B_{k,j}|x_0^{k\nu+j}\le2M_H$.
Split this series into
\[
 p_\sigma(x)=\sum_{k\nu+j<\sigma}B_{k,j}x^{k\nu+j},\qquad
 r_\sigma(x)=\sum_{k\nu+j\ge\sigma}B_{k,j}x^{k\nu+j}.
\]
All sums have $k\ge1,j\ge0$. Since $(x/x_0)^{k\nu+j}\le(x/x_0)^\sigma$
for the indices of $r_\sigma(x)$,
\begin{equation}\label{eq:nonint-local-rem}
 |r_\sigma(x)|\le2M_Hx_0^{-\sigma}x^\sigma,\qquad0<x\le x_0.
\end{equation}
Split \eqref{eq:integral} at $x_0$, decompose the integral over $[0,x_0]$ into the contributions of $p_\sigma(x)$ and $r_\sigma(x)$, and extend the former integral to $[0,\infty)$. Thus,
\[
\begin{aligned}
 T_\nu(t)&=\mathcal P_\sigma+\mathcal E_{\rm loc}
                       +\mathcal E_{\rm out}-\mathcal E_{\rm ext},\\
 \mathcal P_\sigma&=\sum_{k\nu+j<\sigma}B_{k,j}
            \int_0^\infty x^{k\nu+j-1}e^{-\rho x}\dd x,\\
 \mathcal E_{\rm loc}&=\int_0^{x_0}r_\sigma(x)e^{-\rho x}\frac{dx}{x},\qquad
 \mathcal E_{\rm out}=\int_{x_0}^\infty f_\nu(x)e^{-\rho x}\frac{dx}{x},\\
 \mathcal E_{\rm ext}&=\sum_{k\nu+j<\sigma}B_{k,j}
            \int_{x_0}^\infty x^{k\nu+j-1}e^{-\rho x}\dd x.
\end{aligned}
\]
By \eqref{eq:nonint-local-rem}, $|\mathcal E_{\rm loc}|\le C\Gamma(\sigma)\rho^{-\sigma}$, while Lemma \ref{lem:bound} gives $|\mathcal E_{\rm out}|\le e^{-\rho x_0}/(\pi\rho x_0)$.
For $\mathcal E_{\rm ext}$, if $\rho\ge1$ and $\nu_-\le k\nu+j<\sigma$, then
\[
 \int_{x_0}^\infty x^{k\nu+j-1}e^{-\rho x}\dd x
 \le e^{-\rho x_0/2}\int_{x_0}^\infty
 (x^{\nu_- -1}+x^{\sigma-1})e^{-x/2}\dd x.
\]
As $\nu$ varies over $I$, the possible index pairs belong to the finite set $\{(k,j)\in\N\times\mathbb Z_{\ge0}:k\nu_-+j<\sigma\}$, and their coefficients are uniformly bounded by \eqref{eq:H-uniform}. Hence $\mathcal E_{\rm ext}=O_{I,\sigma}(e^{-\rho x_0/2})$.
Evaluating the integrals in $\mathcal P_\sigma$ gives
$C_{k,j}=\Gamma(k\nu+j)B_{k,j}$ and proves the claim.
\end{proof}

\subsection{Rational indices and regrouping}

For irrational $\nu$, equality $k\nu+j=k'\nu+j'$ implies $(k,j)=(k',j')$. The exponent set is locally finite, so ordering the exponents turns \eqref{eq:nonint} into a generalized Poincar\'e expansion. At noninteger rational indices, it admits a simpler form.
\begin{corollary}\label{cor:rational}

Let $\nu=p/q$ be in lowest terms, with $p\ge1$ and $q\ge2$. If $q\mid k$, then $C_{k,j}(\nu,c)=0$. For every $\sigma>0$,
\begin{equation}\label{eq:rational}
 T_{p/q}(t)=\sum_{r=1}^{q-1}\ \sum_{rp/q+n<\sigma}
 \widetilde C_{r,n}\rho^{-(rp/q+n)}+O(\rho^{-\sigma}),
\end{equation}
where $n\ge0$ and $\widetilde C_{r,n}=\sum_{h=0}^{\lfloor n/p\rfloor}C_{r+qh,n-ph}(p/q,c)$. All exponents $rp/q+n$ in this representation are distinct, and the coefficients $\widetilde C_{r,n}$ are unique.
\end{corollary}
\begin{proof}

The factor $\sin(k\pi p/q)$ in \eqref{eq:Bexplicit} vanishes when $q\mid k$. Write each remaining $k$ as $r+qh$, with $1\le r<q$. Then $k\nu+j=rp/q+ph+j$, giving the stated finite sum. If $rp/q+n=r'p/q+n'$, coprimality of $p$ and $q$ implies $q\mid(r-r')$, hence $r=r'$ and $n=n'$.
\end{proof}

\section{Tail expansions for positive integer indices}\label{sec:int}

Fix $m\in\N$. We construct the expansion directly from the integer-order Bessel series, without taking a limit in the noninteger formula.

\subsection{A two-variable representation}

Let $\psi=\Gamma'/\Gamma$ denote the digamma function, and define the entire functions
\begin{equation}\label{eq:Am}
 A_m(x)=2^{-m}\sum_{j=0}^\infty\frac{(-1)^jx^j}{4^jj!(m+j)!},
\end{equation}
\begin{equation}\label{eq:Bm}
 \begin{split}
 B_m(x)={}&-\frac{2^m}\pi\sum_{j=0}^{m-1}
             \frac{(m-j-1)!}{4^jj!}x^j
             -\frac{2\log2}\pi x^mA_m(x)\\
 &-\frac{2^{-m}}\pi x^m\sum_{j=0}^\infty
 \frac{(-1)^j\{\psi(j+1)+\psi(m+j+1)\}}{4^jj!(m+j)!}x^j.
 \end{split}
\end{equation}
The digamma factors grow at most logarithmically in $j$, so both series converge uniformly on every compact subset of $\C$. The standard integer-order series \cite[10.2.2, 10.8.1]{DLMF} give, for $x>0$,
\begin{equation}\label{eq:integer-bessel}
 J_m(\sqrt{x})=x^{m/2}A_m(x),\quad
 Y_m(\sqrt{x})=x^{-m/2}
       \left\{B_m(x)+\frac{A_m(x)}\pi x^m\log x\right\}.
\end{equation}
In particular,
\begin{equation}\label{eq:ABzero}
 A_m(0)=\frac{2^{-m}}{m!},\qquad
 B_m(0)=-\frac{2^m(m-1)!}\pi\ne0.
\end{equation}
Define
\begin{equation}\label{eq:Nm}
 \begin{split}
 \NN_{m,c}(x)={}&c^{-2m}A_m(x)B_m(c^2x)-A_m(c^2x)B_m(x)\\
 &+\frac{2\log c}\pi x^mA_m(x)A_m(c^2x),
 \end{split}
\end{equation}
and, for independent complex variables $x,v$, set
\begin{equation}\label{eq:Gm}
 G_{m,c}(x,v)=\frac{\NN_{m,c}(x)}
 {\pi\left\{\left(B_m(x)+A_m(x)v/\pi\right)^2+x^{2m}A_m(x)^2\right\}}.
\end{equation}

\begin{proposition}\label{prop:Gm}

The function $G_{m,c}$ is holomorphic on a neighborhood of $(0,0)\in\C^2$. For all sufficiently small real $x>0$,
\begin{equation}\label{eq:int-kernel}
 \frac{c^{-m}}\pi L_{m,c}(\sqrt{x})=x^mG_{m,c}(x,x^m\log x).
\end{equation}
\end{proposition}
\begin{proof}

The denominator in \eqref{eq:Gm} is holomorphic in $(x,v)$ and equals $\pi B_m(0)^2\ne0$ at the origin. Its reciprocal is therefore holomorphic near the origin.

To prove the identity, abbreviate $A=A_m(x)$, $A_c=A_m(c^2x)$, $B=B_m(x)$, $B_c=B_m(c^2x)$ and set $v=x^m\log x$. Since $(c^2x)^m\log(c^2x)=c^{2m}v+2c^{2m}x^m\log c$, \eqref{eq:integer-bessel} gives
\[
 \begin{split}
 J_m(\sqrt{x})Y_m(c\sqrt{x})-J_m(c\sqrt{x})Y_m(\sqrt{x})
  =c^{-m}AB_c-c^mA_cB+\frac{2c^m\log c}\pi x^mAA_c.
 \end{split}
\]
The terms containing $v$ cancel exactly. The denominator of \eqref{eq:L} is $x^{-m}\{(B+Av/\pi)^2+x^{2m}A^2\}$, which proves \eqref{eq:int-kernel}. Finally, $(x,x^m\log x)\to(0,0)$ as $x\downarrow0$.
\end{proof}

\subsection{Weighted Taylor expansion and remainder}

Write the convergent Taylor series as
\begin{equation}\label{eq:g}
 G_{m,c}(x,v)=\sum_{r,q\ge0}g_{r,q}x^rv^q.
\end{equation}
The coefficients are real and depend on $m,c$, suppressed in the notation. After substituting $v=x^m\log x$, the monomial $x^rv^q$ has power exponent $r+mq$ in $x$.
\begin{lemma}\label{lem:int-rem}

For an integer $N\ge0$, set $d_N=\lfloor(N+1)/m\rfloor$. There exist $x_0\in(0,1)$ and $C>0$ such that
\begin{equation}\label{eq:int-rem}
 \left|G_{m,c}(x,x^m\log x)
 -\sum_{r+mq\le N}g_{r,q}x^{r+mq}(\log x)^q\right|
 \le Cx^{N+1}(1+|\log x|)^{d_N},
\end{equation}
for $0<x\le x_0$.
\end{lemma}
\begin{proof}
On a closed polydisc in the domain of $G_{m,c}$, Cauchy's estimate gives
\begin{equation}\label{eq:g-bound}
 |g_{r,q}|\le C_0R^{-r}S^{-q}.
\end{equation}
Choose $x_0<1$ so that $x/R\le1/2$ and $x^m|\log x|/S\le1/2$ on
$(0,x_0]$.
Split the sum over $r+mq\ge N+1$ into $0\le q\le d_N$ and $q\ge d_N+1$.
Geometric summation gives, respectively,
\[
\begin{aligned}
 \sum_{q=0}^{d_N}\sum_{r\ge N+1-mq}|g_{r,q}|x^{r+mq}|\log x|^q
 &\le Cx^{N+1}(1+|\log x|)^{d_N},\\
 \sum_{q\ge d_N+1}\sum_{r\ge0}|g_{r,q}|x^{r+mq}|\log x|^q
 &\le Cx^{m(d_N+1)}|\log x|^{d_N+1}.
\end{aligned}
\]
Since $m(d_N+1)-(N+1)\in\{1,\ldots,m\}$ and $x|\log x|$ is bounded,
the second bound is also of the required order.
\end{proof}

\subsection{Coefficient polynomials and logarithmic terms}

For $n\ge0$, define the polynomial
\begin{equation}\label{eq:Qmn}
 Q_{m,n}(u)=\sum_{q=0}^{\lfloor n/m\rfloor}g_{n-mq,q}
       \sum_{h=0}^q\binom qh\Gamma^{(h)}(m+n)(-u)^{q-h}.
\end{equation}
\begin{theorem}\label{th:int}

For every integer $N\ge0$, as $t\to\infty$,
\begin{equation}\label{eq:int-tail}
 T_m(t)=\sum_{n=0}^N\rho^{-(m+n)}Q_{m,n}(\log\rho)
 +O\left(\rho^{-(m+N+1)}(1+\log\rho)^{d_N}\right).
\end{equation}
The degree of $Q_{m,n}$ is at most $\lfloor n/m\rfloor$, and its coefficients do not depend on the truncation order $N$.
\end{theorem}
\begin{proof}
Set $f_m(x)=c^{-m}L_{m,c}(\sqrt x)/\pi$ and $\beta=m+N+1$.
Choose $x_0<1$ in the common range of Proposition \ref{prop:Gm} and
Lemma \ref{lem:int-rem}, and write
\begin{equation}\label{eq:int-local-full}
 p_N(x)=\sum_{r+mq\le N}g_{r,q}x^{m+r+mq}(\log x)^q,\qquad
 \mathcal R_N(x)=f_m(x)-p_N(x).
\end{equation}
The lemma gives $|\mathcal R_N(x)|\le Cx^\beta(1+|\log x|)^{d_N}$.
As in the proof of Theorem \ref{th:nonint}, split \eqref{eq:integral} at $x_0$, decompose the integral over $[0,x_0]$ into the contributions of $p_N(x)$ and $\mathcal R_N(x)$, and extend the former integral to $[0,\infty)$. Thus,
\[
\begin{aligned}
 T_m(t)&=\mathcal P_N+\mathcal E_{\rm loc}
                         +\mathcal E_{\rm out}-\mathcal E_{\rm ext},\\
 \mathcal P_N&=\sum_{r+mq\le N}g_{r,q}
       \int_0^\infty x^{m+r+mq-1}(\log x)^qe^{-\rho x}\dd x,\\
 \mathcal E_{\rm loc}&=\int_0^{x_0}\mathcal R_N(x)e^{-\rho x}\frac{dx}{x},\qquad
 \mathcal E_{\rm out}=\int_{x_0}^\infty f_m(x)e^{-\rho x}\frac{dx}{x},\\
 \mathcal E_{\rm ext}&=\sum_{r+mq\le N}g_{r,q}
       \int_{x_0}^\infty x^{m+r+mq-1}(\log x)^qe^{-\rho x}\dd x.
\end{aligned}
\]
The change of variables $y=\rho x$, with
$1+|\log(y/\rho)|\le(1+\log\rho)(1+|\log y|)$ for $\rho\ge1$, gives
\begin{equation}\label{eq:int-error-int}
 |\mathcal E_{\rm loc}|
 \le C\rho^{-\beta}(1+\log\rho)^{d_N}
       \int_0^\infty y^{\beta-1}(1+|\log y|)^{d_N}e^{-y}\dd y
 =O\bigl(\rho^{-\beta}(1+\log\rho)^{d_N}\bigr).
\end{equation}
The last integral is finite because $\beta>0$.
Lemma \ref{lem:bound} bounds $\mathcal E_{\rm out}$, while
$e^{-\rho x}\le e^{-\rho x_0/2}e^{-x/2}$ on $x\ge x_0$, $\rho\ge1$,
gives $\mathcal E_{\rm ext}=O(e^{-\rho x_0/2})$.
For $\alpha>0$ and $\rho\ge1$, applying Leibniz's rule to the $q$th derivative of $\rho^{-\alpha}\Gamma(\alpha)$ with respect to $\alpha$ yields
\begin{equation}\label{eq:log-integral}
 \int_0^\infty x^{\alpha-1}(\log x)^qe^{-\rho x}\dd x
 =\rho^{-\alpha}\sum_{h=0}^q\binom qh
       \Gamma^{(h)}(\alpha)(-\log\rho)^{q-h}.
\end{equation}
Indeed, for $0<\alpha_-\le\alpha\le\alpha_+<\infty$ and integers $0\le k\le q$, the absolute value $|\partial_\alpha^k(x^{\alpha-1}e^{-\rho x})|$ is bounded by $x^{\alpha_- -1}(1+|\log x|)^q$ on $0<x\le1$ and by $x^{\alpha_+ -1}(1+\log x)^qe^{-x}$ on $x\ge1$. These bounds are integrable, so dominated convergence justifies interchanging differentiation and integration.
Applying \eqref{eq:log-integral} to $\mathcal P_N$ and collecting
$r+mq=n$ gives \eqref{eq:Qmn}. Since $q\le\lfloor n/m\rfloor$,
the degree bound follows.
\end{proof}

\begin{proposition}\label{prop:toplog}

For every integer $q\ge0$, $\deg Q_{m,qm}=q$.
In particular, the first logarithmic term in the expansion of $T_m(t)$ has the form $\rho^{-2m}\log\rho$ and has a negative coefficient.
\end{proposition}
\begin{proof}
Set $\theta_m=[2^{2m}m!(m-1)!]^{-1}$.
Equations \eqref{eq:ABzero}--\eqref{eq:Gm} give $G_{m,c}(0,v)=(1-c^{-2m})\theta_m/(1-\theta_mv)^2$.
Thus, for $q\ge0$,
\begin{align}
 g_{0,q}&=(q+1)(1-c^{-2m})\theta_m^{q+1},\label{eq:g0q}\\*
 [u^q]Q_{m,qm}(u)&=(-1)^q\Gamma((q+1)m)g_{0,q}\ne0.\label{eq:toplog}
\end{align}
Here only $g_{0,q}$ with $h=0$ contributes to $u^q$ in \eqref{eq:Qmn} at $n=qm$, which proves the degree equality.
For $n<m$, no logarithmic term occurs, while at $n=m$ the coefficient of $\rho^{-2m}\log\rho$ is $-\Gamma(2m)g_{0,1}<0$.
\end{proof}

\begin{remark}[Agreement of coefficients before the first logarithmic term]\label{rem:integer-coefficient-limit}
Let $m\in\N$ and $c>1$. For $n=0,\ldots,m-1$, the coefficient $C_{1,n}(\nu,c)$ from Theorem \ref{th:nonint} has a removable singularity at $\nu=m$, and
\[
 \lim_{\substack{\nu\to m\\\nu\notin\N}}C_{1,n}(\nu,c)=Q_{m,n},
\]
where $Q_{m,n}$ is the constant in Theorem \ref{th:int}. Thus the coefficients preceding the first logarithmic term $\rho^{-2m}\log\rho$ agree with the extended values of the noninteger coefficients with $k=1$.
\end{remark}
\begin{proof}
For noninteger $\nu$ near $m$, substitution of \eqref{eq:RSQ} gives
\[
\sin(\pi\nu)S_{\nu,c}(x)Q_{\nu,c}(x)
 =\frac{c^{2\nu}A_+(c^2x,\nu)}{A_-(x,\nu)/\sin(\pi\nu)}
 -\frac{A_+(x,\nu)\{A_-(c^2x,\nu)/\sin(\pi\nu)\}}
 {\{A_-(x,\nu)/\sin(\pi\nu)\}^2}.
\]
By \eqref{eq:Apm} and the reflection formula \eqref{eq:reflection}, for every $0\le n<m$,
\[
 [x^n]\left\{\frac{A_-(x,\nu)}{\sin(\pi\nu)}\right\}
 =\frac{2^\nu\Gamma(\nu-n)}{\pi\,4^nn!}.
\]
Since $n<m$, these coefficients extend holomorphically to $\nu=m$. Equation \eqref{eq:Bm} gives
\[
 \lim_{\nu\to m}[x^n]\left\{\frac{A_-(x,\nu)}{\sin(\pi\nu)}\right\}
 =\frac{2^m(m-n-1)!}{\pi\,4^nn!}
 =-[x^n]B_m(x).
\]
Also, $A_+(x,m)=A_m(x)$, and the constant term of $A_-(x,\nu)/\sin(\pi\nu)$ extends to $-B_m(0)\ne0$ at $\nu=m$. The coefficients through degree $n$ of its reciprocal depend only on the denominator coefficients through degree $n$ and therefore extend holomorphically to $\nu=m$ when $n<m$. The same is consequently true of the coefficients through degree $n$ in the quotients above. Moreover, \eqref{eq:Nm}--\eqref{eq:Gm} yield
\[
 G_{m,c}(x,0)=
 \frac{c^{-2m}A_m(x)B_m(c^2x)-A_m(c^2x)B_m(x)}
 {\pi B_m(x)^2}+O(x^m) \qquad (x\to0).
\]
Thus, for $n<m$,
\[
\begin{aligned}
 &\lim_{\nu\to m}[x^n]\left\{
 \frac{c^{-2\nu}\sin(\pi\nu)}\pi S_{\nu,c}(x)Q_{\nu,c}(x)\right\}\\
 &\quad=[x^n]\left\{
 \frac{c^{-2m}A_m(x)B_m(c^2x)}{\pi B_m(x)^2}
 -\frac{A_m(c^2x)}{\pi B_m(x)}\right\}
 =[x^n]G_{m,c}(x,0)=g_{n,0}.
\end{aligned}
\]
Finally, $\Gamma(\nu+n)$ is holomorphic at $\nu=m$, and only $q=0$ occurs in \eqref{eq:Qmn}. The coefficient definition in Theorem \ref{th:nonint} therefore gives the removable singularity and the limit $\Gamma(m+n)g_{n,0}=Q_{m,n}$.
\end{proof}

\section{Tail expansion at index zero}\label{sec:zero}

We fix $\nu=0$ and expand the tail in powers of $1/M$, where $M=\log(4\rho)-\gamma$, as $t\to\infty$.

The expansions $J_0(z)=1+O(z^2)$ and $Y_0(z)=2(\log(z/2)+\gamma)/\pi+O(z^2|\log z|)$ \cite[10.2.2, 10.8.2]{DLMF} imply
\begin{equation}\label{eq:zero-local}
 \frac1\pi L_{0,c}(z)
 =\frac{2\log c}{\{\log(4/z^2)-2\gamma\}^2+\pi^2}+E_c(z),
 \qquad |E_c(z)|\le Cz^2,
\end{equation}
for all sufficiently small $z>0$. Indeed, the numerator of \eqref{eq:L} is $2\log c/\pi+O(z^2|\log z|)$, and the denominator is $1+4(\log(z/2)+\gamma)^2/\pi^2+O(z^2\log^2z)$. The relative error in the denominator is $O(z^2)$, and hence
\[
 |E_c(z)|\le Cz^2\frac{1+|\log z|}{1+|\log z|^2}\le Cz^2.
\]

Define the entire function
\begin{equation}\label{eq:H0}
 H_0(w)=\frac{e^{\gamma w}}{\Gamma(1-w)}=\sum_{n=0}^\infty h_nw^n.
\end{equation}
On the complex disc $|w|<1$, choose the holomorphic logarithm
$\log\Gamma(1-w)$ that vanishes at $w=0$. It is uniquely determined because
$\Gamma(1-w)$ is holomorphic and nonvanishing on this simply connected disc,
and its convergent series expansion is
\begin{equation}\label{eq:logGamma}
 \log\Gamma(1-w)
 =\gamma w+\sum_{r=2}^\infty\frac{\zeta(r)}r w^r,
 \qquad |w|<1.
\end{equation}
Therefore,
\begin{equation}\label{eq:logH0}
 H_0(w)
 =\exp\{\gamma w-\log\Gamma(1-w)\}
 =\exp\left\{-\sum_{r=2}^\infty\frac{\zeta(r)}r w^r\right\}.
\end{equation}
Since $H_0$ itself is entire, its Taylor series converges on all of $\C$.
The logarithmic series above and the series representation in \eqref{eq:logH0}
are used for $|w|<1$. In particular,
\begin{equation}\label{eq:hn}
 h_0=1,\quad h_1=0,\quad h_2=-\frac{\zeta(2)}2,\quad
 h_3=-\frac{\zeta(3)}3,\quad h_4=\frac{\pi^4}{1440}.
\end{equation}

\begin{theorem}\label{th:zero}

For every integer $N\ge0$,
\begin{equation}\label{eq:zero-tail}
 T_0(t)=2\log c\left\{\sum_{n=0}^N\frac{n!h_n}{M^{n+1}}
                       +O(M^{-N-2})\right\},\qquad t\to\infty.
\end{equation}
\end{theorem}
\begin{proof}
Changing variables $y=\rho x$ in \eqref{eq:integral} gives
\begin{equation}\label{eq:integral-y}
 T_\nu(t)=\frac{c^{-\nu}}\pi\int_0^\infty
 L_{\nu,c}(\sqrt{y/\rho})e^{-y}\frac{dy}{y}.
\end{equation}
Put $A=M-\gamma$, $Y=e^{A/2}$, and fix $0<\varepsilon<R<1$.
For $t$ large, $A>0$ and $Y/\rho=2e^{-\gamma}\rho^{-1/2}\to0$, so
\eqref{eq:zero-local} applies on $0<y\le Y$. With
$a_A(y)=\{(A-\log y)^2+\pi^2\}^{-1}$, split the integral as
\[
\begin{aligned}
 T_0(t)&=2\log c\,I_Y(A)+\mathcal E_{\rm ker}+\mathcal E_{\rm out},
 \qquad I_Y(A)=\int_0^Y a_A(y)e^{-y}\frac{dy}{y},\\
 \mathcal E_{\rm ker}&=\int_0^Y E_c(\sqrt{y/\rho})e^{-y}\frac{dy}{y},
 \qquad \mathcal E_{\rm out}=\frac1\pi\int_Y^\infty
 L_{0,c}(\sqrt{y/\rho})e^{-y}\frac{dy}{y}.
\end{aligned}
\]
The local error bound \eqref{eq:zero-local} gives
$|\mathcal E_{\rm ker}|\le(C/\rho)\int_0^Y e^{-y}\dd y\le C/\rho=O(e^{-M})$.
Lemma \ref{lem:bound} also gives $|\mathcal E_{\rm out}|\le e^{-Y}/(\pi Y)$.
Both are $O(M^{-r})$ for every fixed $r>0$, hence
\begin{equation}\label{eq:IA}
 T_0(t)=2\log c\,I_Y(A)+O(M^{-r}).
\end{equation}
For $I_Y(A)$, use the identity
$ (q^2+\pi^2)^{-1}=\pi^{-1}\int_0^\infty e^{-qu}\sin(\pi u)\dd u$
for $q>0$. Here $q=A-\log y\ge A/2$.
Writing $J_Y(u)=\int_0^Y e^{-y}y^{u-1}\dd y$, we have
$J_Y(u)\le\Gamma(u)$ for $0<u\le1$ and $J_Y(u)\le Y^u/u$ for $u\ge1$.
Since $|\sin(\pi u)|\Gamma(u)$ is bounded near zero and
$e^{-Au}Y^u/u=e^{-Au/2}/u$, Fubini's theorem applies.
Split the $u$-integral at $\varepsilon$ and extend the inner $y$-integral
only on $0<u\le\varepsilon$:
\[
\begin{aligned}
 I_Y(A)&=\int_0^\varepsilon e^{-Mu}H_0(u)\dd u
                  +\mathcal E_u-\mathcal E_\Gamma,\\
 \mathcal E_u&=\frac1\pi\int_\varepsilon^\infty
                         e^{-Au}\sin(\pi u)J_Y(u)\dd u,\\
 \mathcal E_\Gamma&=\frac1\pi\int_0^\varepsilon e^{-Au}\sin(\pi u)
                  \int_Y^\infty e^{-y}y^{u-1}\dd y\dd u.
\end{aligned}
\]
The principal term follows from the reflection formula \eqref{eq:reflection} and $A=M-\gamma$.
The bound $J_Y(u)\le Y^u/u$, valid for all $u>0$, and $\varepsilon<1<Y$ give
\[
 |\mathcal E_u|\le\frac{2e^{-\varepsilon A/2}}{\pi\varepsilon A},
 \qquad |\mathcal E_\Gamma|\le C e^{-Y}.
\]
Finally expand $H_0$ by \eqref{eq:H0} and extend the integrals of the terms through degree $N$ to $[0,\infty)$:
\[
\begin{gathered}
 I_Y(A)=\sum_{n=0}^Nh_n\int_0^\infty e^{-Mu}u^n\dd u
       +\mathcal E_{\rm Tay}-\mathcal E_{\rm ext}
       +\mathcal E_u-\mathcal E_\Gamma,\\
 \mathcal E_{\rm Tay}=\int_0^\varepsilon e^{-Mu}
                \left(H_0(u)-\sum_{n=0}^Nh_nu^n\right)\dd u,\qquad
 \mathcal E_{\rm ext}=\sum_{n=0}^Nh_n\int_\varepsilon^\infty
                                           e^{-Mu}u^n\dd u.
\end{gathered}
\]
Cauchy's estimate on $|w|=R$ bounds the Taylor remainder by $C_Nu^{N+1}$
for $0\le u\le\varepsilon$. Thus
$|\mathcal E_{\rm Tay}|\le C_N(N+1)!M^{-N-2}$.
For $M\ge1$, $e^{-Mu}\le e^{-M\varepsilon/2}e^{-u/2}$ on
$u\ge\varepsilon$, so $\mathcal E_{\rm ext}=O_N(e^{-M\varepsilon/2})$.
Combining these bounds with \eqref{eq:IA}, with $r>N+2$, proves the result.
\end{proof}

In particular,
\begin{equation}\label{eq:zero-first}
 T_0(t)=2\log c\left\{M^{-1}-\zeta(2)M^{-3}
              -2\zeta(3)M^{-4}+\frac{\pi^4}{60}M^{-5}+O(M^{-6})\right\}.
\end{equation}

\section{Uniform crossover as the index approaches zero}\label{sec:cross}

We now let $\nu\downarrow0$ and $t\to\infty$ simultaneously, with $\Lambda=\nu\{\log(4\rho)-\gamma\}$ in a fixed compact subset of $(0,\infty)$. In this regime, $t=(b^2/2)\exp(\gamma+\Lambda/\nu)$, so $t$ diverges exponentially in $1/\nu$ as $\nu\downarrow0$. The key is to sum together the terms with powers $\rho^{-k\nu}$.

\subsection{Uniform small-argument estimates}

For complex $\alpha$ with $|\alpha|<1$, define
\begin{equation}\label{eq:Nalpha}
 \NN_\alpha(z)=\sum_{j=0}^\infty
 \frac{(-1)^j(z^2/4)^j}{j!(1+\alpha)_j},
 \qquad (1+\alpha)_j=\prod_{h=1}^j(h+\alpha).
\end{equation}
We set $(1+\alpha)_0=1$. Local uniform convergence makes this series jointly holomorphic for $|\alpha|<1$, $z\in\C$. For real $z>0$, comparison with the Bessel series gives $\NN_\alpha(z)=\Gamma(1+\alpha)(2/z)^\alpha J_\alpha(z)$. In particular, $\NN_\alpha(0)=1$.
\begin{lemma}\label{lem:Nalpha}

For every $\alpha_0\in(0,1)$, there exist $z_0,C>0$ such that
\begin{equation}\label{eq:Nalpha-bound}
 |\NN_\alpha(z)-1|\le C|z|^2,
\end{equation}
for complex $\alpha,z$ with $|\alpha|\le\alpha_0$ and $|z|\le z_0$. Moreover, for real $0<\nu\le\alpha_0$ and $0<z\le z_0$,
\begin{equation}\label{eq:Npm-difference}
 |\NN_\nu(z)-\NN_{-\nu}(z)|\le C\nu z^2.
\end{equation}
\end{lemma}
\begin{proof}
The bounds $|h+\alpha|\ge h-\alpha_0$ and
\[
 \partial_\alpha(1+\alpha)_j^{-1}
 =-(1+\alpha)_j^{-1}\sum_{h=1}^j(h+\alpha)^{-1}
\]
give locally uniform convergence of both the defining series and its
$\alpha$-derivative. Since every nonconstant term contains $z^2$, we obtain
\eqref{eq:Nalpha-bound}. Moreover, the $\alpha$-derivative of the constant
term is zero, so $|\partial_\alpha\NN_\alpha(z)|\le C|z|^2$ on the same set.
Hence, for real $0<\nu\le\alpha_0$ and $0<z\le z_0$,
\[
 \left|\NN_\nu(z)-\NN_{-\nu}(z)\right|
 =\left|\int_{-\nu}^{\nu}\partial_\alpha\NN_\alpha(z)\,\mathrm d\alpha\right|
 \le 2C\nu z^2.
\]
After adjusting $C$, this gives \eqref{eq:Npm-difference}.
\end{proof}

For real $0<\nu<1$, set
\begin{equation}\label{eq:qnu}
 D_\nu=\frac{\Gamma(1-\nu)}{\Gamma(1+\nu)},\qquad
 q_\nu(z)=D_\nu(z/2)^{2\nu}.
\end{equation}

\begin{lemma}\label{lem:small}

Fix $q_*\in(0,1)$. There exist $\nu_0,z_0,C>0$ such that, for $0<\nu\le\nu_0$, $0<z\le z_0$, and $q_\nu(z)\le q_*$,
\begin{equation}\label{eq:small}
 \frac{c^{-\nu}}\pi L_{\nu,c}(z)
 =(1-c^{-2\nu})\frac{\sin(\pi\nu)}\pi
 \frac{q_\nu(z)}{1-2q_\nu(z)\cos(\pi\nu)+q_\nu(z)^2}
 (1+\varepsilon_{\nu,c}(z)),
\end{equation}
with the uniform bound $|\varepsilon_{\nu,c}(z)|\le Cz^2$.
\end{lemma}
\begin{proof}

We estimate the three factors in \eqref{eq:ratioidentity} in turn.

\paragraph{Step 1: estimate of $J_{-\nu}(cz)/J_{-\nu}(z)$}

In Lemma \ref{lem:Nalpha}, take $\nu_0<\alpha_0<1$ and decrease $z_0$ until $|\NN_\alpha(z)-1|\le1/2$. Decrease it further so that $cz_0$ also lies in the lemma's range, allowing the same estimates at $z$ and $cz$. Then $|\NN_{-\nu}(z)|\ge1/2$, and \eqref{eq:Nalpha-bound} gives
\[
 \frac{J_{-\nu}(cz)}{J_{-\nu}(z)}
 =c^{-\nu}\frac{\NN_{-\nu}(cz)}{\NN_{-\nu}(z)}
 =c^{-\nu}(1+O(z^2))
\]
uniformly in the stated range.

\paragraph{Step 2: estimate of $r_\nu(cz)-r_\nu(z)$}

By \eqref{eq:Npm-difference},
\[
 \frac{\NN_\nu(z)}{\NN_{-\nu}(z)}
 =1+\frac{\NN_\nu(z)-\NN_{-\nu}(z)}{\NN_{-\nu}(z)}
 =1+O(\nu z^2)
\]
uniformly in the stated range. Therefore,
\begin{equation}\label{eq:rnu-small}
 r_\nu(z):=\frac{J_\nu(z)}{J_{-\nu}(z)}
 =q_\nu(z)\frac{\NN_\nu(z)}{\NN_{-\nu}(z)}
 =q_\nu(z)(1+\delta_\nu(z)),\qquad
 |\delta_\nu(z)|\le C\nu z^2.
\end{equation}
Since $q_\nu(cz)=c^{2\nu}q_\nu(z)$,
\[
 r_\nu(cz)-r_\nu(z)
 =q_\nu(z)\{c^{2\nu}-1+c^{2\nu}\delta_\nu(cz)-\delta_\nu(z)\}.
\]
Here $2\nu\log c\le c^{2\nu}-1\le2\nu(\log c)c^{2\nu_0}$ for $0<\nu\le\nu_0$. Thus $(c^{2\nu}\delta_\nu(cz)-\delta_\nu(z))/(c^{2\nu}-1)=O(z^2)$, and $r_\nu(cz)-r_\nu(z)=q_\nu(z)(c^{2\nu}-1)(1+O(z^2))$.

\paragraph{Step 3: estimate of $1-2r_\nu(z)\cos(\pi\nu)+r_\nu(z)^2$}

Set $D(q)=1-2q\cos(\pi\nu)+q^2$. For $0\le q\le q_*$, $D(q)=(1-q)^2+2q(1-\cos(\pi\nu))\ge(1-q_*)^2$. By \eqref{eq:rnu-small}, $|D(r_\nu(z))-D(q_\nu(z))|\le C\nu q_\nu(z)z^2$. Decrease $z_0$ until this difference is at most $(1-q_*)^2/2$. Then $\frac1{D(r_\nu(z))}=\frac1{D(q_\nu(z))}(1+O(z^2))$ uniformly. Substitute these estimates into \eqref{eq:ratioidentity} and use $c^{-2\nu}(c^{2\nu}-1)=1-c^{-2\nu}$ to obtain \eqref{eq:small}.
\end{proof}

\subsection{Coefficient functions and uniform Taylor remainders}

In the proof of Theorem \ref{th:cross}, the normalized tail probability
$T_\nu(t)/(1-c^{-2\nu})$ is approximated by a finite sum of terms
$e^{-k\Lambda}G_k(\nu)$, with $G_k$ defined below. We first obtain the
Taylor coefficients of $G_k$ and a uniform remainder estimate, and then
sum the coefficients to construct the coefficient functions $F_n$ of the
crossover expansion.

For $k\in\N$, set
\begin{equation}\label{eq:Gk}
 G_k(w)=\frac{D_w^ke^{-\gamma kw}}{\Gamma(1-kw)},\qquad
 D_w=\frac{\Gamma(1-w)}{\Gamma(1+w)}.
\end{equation}
Since $D_w$ is holomorphic on $|w|<1$ and the reciprocal gamma function is
entire, $G_k$ is also holomorphic on this disc. For each integer $n\ge0$,
denote its Taylor coefficient at the origin by $P_n(k)=G_k^{(n)}(0)/n!$.

Applying the log-gamma series \eqref{eq:logGamma} at $w,-w,kw$ gives, for $|w|<1/k$,
\begin{equation}\label{eq:logGk}
 \log G_k(w)=\sum_{r=2}^\infty\frac{\zeta(r)}r
             \bigl(2\ind_{\{r\text{ is odd}\}}k-k^r\bigr)w^r.
\end{equation}
Consequently, on this disc,
\begin{equation}\label{eq:Pn}
 \sum_{n=0}^\infty P_n(k)w^n
 =\exp\left\{\sum_{r=2}^\infty\frac{\zeta(r)}r
       \bigl(2\ind_{\{r\text{ is odd}\}}k-k^r\bigr)w^r\right\}.
\end{equation}
In the expansion of the right-hand side, only finitely many products
contribute to the coefficient of $w^n$. The coefficient of $w^r$ in the
exponent has degree at most $r$ in $k$, so each such product has degree at
most $n$. Thus every $P_n$ is a polynomial in $k$, with
\begin{equation}\label{eq:Pn-degree}
 \deg P_n\le n.
\end{equation}
The Taylor series of $G_k$ converges on $|w|<1$, whereas the exponential
representation \eqref{eq:Pn} is used only for $|w|<1/k$. The first
coefficients are
\begin{equation}\label{eq:Pfirst}
 \begin{aligned}
 P_0(k)&=1,\qquad P_1(k)=0,\qquad P_2(k)=-\tfrac12\zeta(2)k^2,\\
 P_3(k)&=\tfrac13\zeta(3)(2k-k^3),\qquad
 P_4(k)=\tfrac{\pi^4}{1440}k^4.
 \end{aligned}
\end{equation}

The proof of Theorem \ref{th:cross} uses the Taylor expansion for
$1\le k\le\lfloor\nu^{-1/2}\rfloor$. We next establish a remainder
estimate uniform in this range.

\begin{lemma}\label{lem:Grem}
For every integer $N\ge0$, there exists a constant $C_N>0$, depending only
on $N$, such that
\begin{equation}\label{eq:Grem}
 \left|G_k(\nu)-\sum_{n=0}^NP_n(k)\nu^n\right|
 \le C_N(k\nu)^{N+1},
\end{equation}
whenever $0<\nu\le1/16$ and $1\le k\le\lfloor\nu^{-1/2}\rfloor$.
\end{lemma}
\begin{proof}
The log-gamma series \eqref{eq:logGamma} gives a constant $C_0>0$ such that
$|\log D_w-2\gamma w|\le C_0|w|^3$ for $|w|\le1/2$.
Hence, for $k\ge1$ and $|w|\le1/(2k)$,
\[
 \left|k(\log D_w-\gamma w)\right|
 \le |\gamma|\,k|w|+C_0k|w|^3
 \le \frac{|\gamma|}{2}+\frac{C_0}{8k^2}
 \le \frac{|\gamma|}{2}+\frac{C_0}{8}.
\]
It follows that $|D_w^ke^{-\gamma kw}|\le\exp(|\gamma|/2+C_0/8)$,
with a bound independent of $k$. Moreover, $|kw|\le1/2$, so the entire
reciprocal gamma function satisfies
$|1/\Gamma(1-kw)|\le\sup_{|u|\le1/2}|1/\Gamma(1-u)|<\infty$.
This supremum is over a fixed compact set and is again independent of $k$.
Together these bounds give a constant $C>0$ such that
\[
 \sup_{k\ge1}\ \sup_{|w|\le1/(2k)}|G_k(w)|\le C.
\]
Since $G_k$ is holomorphic in a neighborhood of each closed disc
$|w|\le1/(2k)$, Cauchy's coefficient estimate on its boundary gives
$|P_n(k)|\le C(2k)^n$ for $n\ge0$, where $C$ is independent of both $k$ and $n$.
If $0<\nu\le1/16$ and $k\le\nu^{-1/2}$, then
$2k\nu\le2\sqrt\nu\le1/2$. Consequently,
\[
 \left|G_k(\nu)-\sum_{n=0}^NP_n(k)\nu^n\right|
 \le C\sum_{n=N+1}^\infty(2k\nu)^n
 \le 2C(2k\nu)^{N+1}.
\]
Absorbing the factor $2^{N+2}$ into a constant $C_N$ depending only on $N$
proves \eqref{eq:Grem}.
\end{proof}

We now sum the Taylor coefficients $P_n(k)$ with exponential weights to
define the coefficient functions of the crossover expansion. For each
integer $n\ge0$ and real $\lambda>0$, set
\begin{equation}\label{eq:Fn}
 F_n(\lambda)=\sum_{k=1}^\infty P_n(k)e^{-k\lambda}.
\end{equation}
The degree bound \eqref{eq:Pn-degree} and exponential decay imply that
each series converges absolutely and uniformly on every compact subset
of $(0,\infty)$. For integers $j\ge0$, write
\[
 S_j(\lambda)=\sum_{k\ge1}k^je^{-k\lambda}
 =\left(-\frac{\mathrm d}{\mathrm d\lambda}\right)^j\frac1{e^\lambda-1}.
\]
In particular,
\begin{equation}\label{eq:Ffirst}
 F_0(\lambda)=\frac1{e^\lambda-1},\qquad F_1(\lambda)=0,\qquad
 F_2(\lambda)=-\frac{\zeta(2)}2
        \frac{e^{-\lambda}(1+e^{-\lambda})}{(1-e^{-\lambda})^3}.
\end{equation}

\subsection{Crossover expansion and conditional hitting limit}
\begin{theorem}\label{th:cross}

Let $N\ge0$ be an integer and $K\subset(0,\infty)$ be nonempty and compact. There exist $C_{N,K},\nu_{N,K}>0$ such that
\begin{equation}\label{eq:cross}
 \left|\frac{T_\nu(t)}{1-c^{-2\nu}}
            -\sum_{n=0}^N\nu^nF_n(\Lambda)\right|
 \le C_{N,K}\nu^{N+1},
\end{equation}
whenever $0<\nu\le\nu_{N,K}$ and $\Lambda=\nu\{\log(4\rho)-\gamma\}\in K$.
\end{theorem}
\begin{proof}
Let $\alpha=\min K>0$ and put
\[
\begin{gathered}
 y_*=e^{\alpha/(4\nu)},\qquad m_\nu=\lfloor\nu^{-1/2}\rfloor,\qquad
 A_{\nu,t}=D_\nu(4\rho)^{-\nu},\qquad
 b_k=\frac{\sin(k\pi\nu)}\pi A_{\nu,t}^k,\\
 \widehat f_\nu(y)=\frac{c^{-\nu}L_{\nu,c}(\sqrt{y/\rho})}{\pi(1-c^{-2\nu})},
 \qquad B_\nu(q)=\frac{\sin(\pi\nu)}\pi
                  \frac q{1-2q\cos(\pi\nu)+q^2}.
\end{gathered}
\]
All bounds below are uniform for $\Lambda\in K$.

\paragraph{Step 1: localization and the kernel error.}
For $0<y\le y_*$, set $z=\sqrt{y/\rho}$. Then
\begin{equation}\label{eq:loc}
 z^2\le4e^{-\gamma}e^{-3\alpha/(4\nu)},\qquad
 q_\nu(z)=A_{\nu,t}y^\nu.
\end{equation}
Since $\log D_\nu=2\gamma\nu+O(\nu^3)$,
$\log q_\nu(z)\le-3\alpha/4+O(\nu)$.
Thus, for all sufficiently small $\nu$, Lemma \ref{lem:small} applies
uniformly for $\Lambda\in K$ and $0<y\le y_*$, with $q_*=q_K:=e^{-\alpha/2}<1$.
Splitting \eqref{eq:integral-y} at $y_*$ gives
\[
\begin{gathered}
 \frac{T_\nu(t)}{1-c^{-2\nu}}
 =\int_0^{y_*}B_\nu(A_{\nu,t}y^\nu)e^{-y}\frac{dy}{y}
              +\mathcal E_{\rm ker}+\mathcal E_{\rm out},\\
 \mathcal E_{\rm ker}=\int_0^{y_*}
   \bigl(\widehat f_\nu(y)-B_\nu(A_{\nu,t}y^\nu)\bigr)e^{-y}\frac{dy}{y},\qquad
 \mathcal E_{\rm out}=\int_{y_*}^\infty\widehat f_\nu(y)e^{-y}\frac{dy}{y}.
\end{gathered}
\]
For $0<\nu<1$ and $0\le q\le q_K$, $0\le B_\nu(q)\le C_K\nu q$.
Also $A_{\nu,t}\le q_K$, since $y_*\ge1$. Consequently,
\begin{equation}\label{eq:main-mass}
 \int_0^{y_*}B_\nu(A_{\nu,t}y^\nu)e^{-y}\frac{dy}{y}
 \le C_K A_{\nu,t}\Gamma(1+\nu)\le C'_K.
\end{equation}
By Lemma \ref{lem:small}, \eqref{eq:loc}--\eqref{eq:main-mass}, and Lemma \ref{lem:bound},
\[
 |\mathcal E_{\rm ker}|\le C_K y_*/\rho
       =O_K(e^{-3\alpha/(4\nu)}),\qquad
 |\mathcal E_{\rm out}|\le C\nu^{-1}e^{-y_*}/y_*.
\]
Here $1-c^{-2\nu}\sim2\nu\log c$. Both errors are smaller than
every fixed power of $\nu$, so for every fixed $r>0$,
\begin{equation}\label{eq:cross-local}
 \frac{T_\nu(t)}{1-c^{-2\nu}}
 =\int_0^{y_*}B_\nu(A_{\nu,t}y^\nu)e^{-y}\frac{dy}{y}
                                      +O_{r,K}(\nu^r).
\end{equation}

\paragraph{Step 2: series expansion and truncation.}
By \eqref{eq:poisson}, $B_\nu(q)=\pi^{-1}\sum_{k\ge1}\sin(k\pi\nu)q^k$.
The inequalities $q^k\le q_K^{k-1}A_{\nu,t}y^\nu$ and
$|\sin(k\pi\nu)|/\pi\le k\nu$ yield
\begin{equation}\label{eq:fubini-cross}
 \int_0^{y_*}\sum_{k\ge1}|b_k|y^{k\nu}e^{-y}\frac{dy}{y}
 \le A_{\nu,t}\Gamma(1+\nu)\sum_{k\ge1}kq_K^{k-1}\le C_K.
\end{equation}
Fubini's theorem therefore allows us to split the series at $m_\nu$:
\[
\begin{aligned}
 \int_0^{y_*}B_\nu(A_{\nu,t}y^\nu)e^{-y}\frac{dy}{y}
 &=\sum_{k=1}^{m_\nu}b_k\int_0^{y_*}y^{k\nu-1}e^{-y}\dd y+\mathcal E_k,\\
 \mathcal E_k&=\sum_{k>m_\nu}b_k\int_0^{y_*}y^{k\nu-1}e^{-y}\dd y.
\end{aligned}
\]
Restricting \eqref{eq:fubini-cross} to $k>m_\nu$ gives
$|\mathcal E_k|\le C_K(m_\nu+1)q_K^{m_\nu}=O_K(e^{-c_K/\sqrt\nu})$
for some $c_K>0$.

\paragraph{Step 3: extending the retained integrals.}
The geometric expansion is valid only on the localized interval, so we
extend the integrals only after truncating in $k$. Thus
\[
\begin{gathered}
 \sum_{k=1}^{m_\nu}b_k\int_0^{y_*}y^{k\nu-1}e^{-y}\dd y
 =\sum_{k=1}^{m_\nu}b_k\int_0^\infty y^{k\nu-1}e^{-y}\dd y
   -\mathcal E_{\rm ext},\\
 \mathcal E_{\rm ext}=\sum_{k=1}^{m_\nu}b_k
                  \int_{y_*}^\infty y^{k\nu-1}e^{-y}\dd y.
\end{gathered}
\]
For $k\le m_\nu$, $k\nu\le\sqrt\nu<1$. Since $y_*>1$,
$|\mathcal E_{\rm ext}|\le\pi^{-1}e^{-y_*}\sum_{k\ge1}q_K^k$.
The gamma integral and reflection formula give
\[
 b_k\Gamma(k\nu)=\frac{D_\nu^k(4\rho)^{-k\nu}}{\Gamma(1-k\nu)}
                 =e^{-k\Lambda}G_k(\nu).
\]
Thus the exact decomposition and its consequence are
\begin{equation}\label{eq:cross-sum}
\begin{split}
 \frac{T_\nu(t)}{1-c^{-2\nu}}
 &=\sum_{k=1}^{m_\nu}e^{-k\Lambda}G_k(\nu)
   +\mathcal E_{\rm ker}+\mathcal E_{\rm out}
   +\mathcal E_k-\mathcal E_{\rm ext}\\
 &=\sum_{k=1}^{m_\nu}e^{-k\Lambda}G_k(\nu)+O_{r,K}(\nu^r).
\end{split}
\end{equation}

\paragraph{Step 4: Taylor expansion and resummation.}
Take $\nu\le1/16$ to apply Lemma \ref{lem:Grem}. Write
\[
\begin{gathered}
 \sum_{k=1}^{m_\nu}e^{-k\Lambda}G_k(\nu)
 =\sum_{n=0}^N\nu^nF_n(\Lambda)+\mathcal E_{\rm Tay}-\mathcal E_{\rm sum},\\
 \mathcal E_{\rm Tay}=\sum_{k=1}^{m_\nu}e^{-k\Lambda}
                    \left(G_k(\nu)-\sum_{n=0}^NP_n(k)\nu^n\right),\qquad
 \mathcal E_{\rm sum}=\sum_{n=0}^N\nu^n
                              \sum_{k>m_\nu}P_n(k)e^{-k\Lambda}.
\end{gathered}
\]
The Taylor remainder satisfies
$|\mathcal E_{\rm Tay}|\le C_N\nu^{N+1}\sum_{k\ge1}k^{N+1}e^{-k\alpha}
\le C_{N,K}\nu^{N+1}$.
By \eqref{eq:Pn-degree}, $|P_n(k)|\le C_n(1+k)^n$ and
$\sum_{k>m_\nu}(1+k)^ne^{-k\alpha}\le C_{n,K}e^{-\alpha m_\nu/2}$.
Hence $\mathcal E_{\rm sum}$ is smaller than every fixed power of $\nu$.
Combining these estimates with \eqref{eq:cross-sum}, with $r>N+1$,
proves the theorem for a sufficiently small common threshold $\nu_{N,K}>0$.
\end{proof}

\begin{corollary}\label{cor:cross}

Let $0<\nu_j\downarrow0$ and $t_j>0$ satisfy $\Lambda(\nu_j,t_j)\to\lambda\in(0,\infty)$. Then $t_j\to\infty$ and
\begin{equation}\label{eq:cross-limit}
 \frac{T_{\nu_j}(t_j)}{2\nu_j\log c}\longrightarrow\frac1{e^\lambda-1}.
\end{equation}
Moreover, setting $\tau_j=\tau_{a,b}^{(\nu_j)}$, the probability of eventual hitting conditional on no hit by time $t_j$ satisfies
\begin{equation}\label{eq:conditional-hitting-limit}
 \Pp_a^{(\nu_j)}(\tau_j<\infty\mid\tau_j>t_j)\longrightarrow e^{-\lambda}.
\end{equation}
\end{corollary}
\begin{proof}

Set $\Lambda_j=\Lambda(\nu_j,t_j)$. Since $\Lambda_j/\nu_j\to\infty$, the definition of $\Lambda$ gives $t_j\to\infty$. For all sufficiently large $j$, $\Lambda_j\in K=[\lambda/2,2\lambda]$. Theorem \ref{th:cross} with $N=0$ and $F_0(u)=(e^u-1)^{-1}$ from \eqref{eq:Ffirst} give
\[
 q_j:=\frac{T_{\nu_j}(t_j)}{1-c^{-2\nu_j}}
 =F_0(\Lambda_j)+O(\nu_j)\longrightarrow\frac1{e^\lambda-1}.
\]
Since $(1-c^{-2\nu_j})/(2\nu_j\log c)\to1$, this proves \eqref{eq:cross-limit}. Splitting the event of no hit by time $t_j$ into eventual hitting and never hitting, and using $\Pp_a^{(\nu_j)}(\tau_j<\infty)=c^{-2\nu_j}$, gives
\[
 \Pp_a^{(\nu_j)}(\tau_j>t_j)
 =T_{\nu_j}(t_j)+1-c^{-2\nu_j}>0.
\]
Consequently,
\[
\Pp_a^{(\nu_j)}(\tau_j<\infty\mid\tau_j>t_j)
 =\frac{T_{\nu_j}(t_j)}{T_{\nu_j}(t_j)+1-c^{-2\nu_j}}
 =\frac{q_j}{1+q_j}
 \longrightarrow\frac{F_0(\lambda)}{1+F_0(\lambda)}=e^{-\lambda}.
\]
\end{proof}

\section{Explicit coefficients and comparison with existing results}\label{sec:examples}

\subsection{Low-order coefficients for noninteger indices}

For noninteger $\nu>0$, set
\begin{equation}\label{eq:dnu}
 d_\nu=2^{-2\nu}\frac{\Gamma(1-\nu)}{\Gamma(1+\nu)}.
\end{equation}
By \eqref{eq:Jpm}, $R_\nu(0)=d_\nu$, $S_{\nu,c}(0)=1$, and $Q_{\nu,c}(0)=(c^{2\nu}-1)d_\nu$. Thus \eqref{eq:Bexplicit} and the reflection formula \eqref{eq:reflection} give
\begin{equation}\label{eq:pure}
 C_{k,0}(\nu,c)
 =(1-c^{-2\nu})\frac{d_\nu^k}{\Gamma(1-k\nu)},
 \qquad k\ge1.
\end{equation}
When $k\nu\in\N$, interpret $1/\Gamma(1-k\nu)=0$.

For $k=1$, \eqref{eq:Bexplicit} gives
\begin{equation}\label{eq:C1j}
 C_{1,j}(\nu,c)
 =\Gamma(\nu+j)\frac{c^{-2\nu}\sin(\pi\nu)}{\pi}
 [x^j]\{S_{\nu,c}(x)Q_{\nu,c}(x)\}.
\end{equation}
The constants from HKS \cite{HKS21} used below are
\[
\begin{aligned}
 \alpha_{\lambda,c}&=c^\lambda-c^{-\lambda}\quad(\lambda\in\mathbb R),
 &\eta_\nu&=\frac1{2(1-\nu)},\qquad \xi_\nu=2d_\nu\cos(\pi\nu),\\
 \beta_{\nu,c}&=\frac c4\left(\frac{\alpha_{\nu-1,c}}{\nu-1}
                    -\frac{\alpha_{\nu+1,c}}{\nu+1}\right),
 &\sigma_\nu&=\frac{2\nu-3}{16(\nu-2)(\nu-1)^2}.
\end{aligned}
\]
Put $a_\pm(x)=A_\pm(x,\nu)/A_\pm(0,\nu)$. Equation \eqref{eq:Apm} gives
\[
 a_\pm(x)=1-\frac{x}{4(1\pm\nu)}
 +\frac{x^2}{32(1\pm\nu)(2\pm\nu)}+O(x^3).
\]
Define
\[
 \chi_{\nu,c}=\frac{c^2}{32}\left\{
 \frac{\alpha_{\nu-2,c}}{(\nu-1)(\nu-2)}
 +\frac{\alpha_{\nu+2,c}}{(\nu+1)(\nu+2)}
 -\frac{2\alpha_{\nu,c}}{\nu^2-1}\right\}.
\]
Equation \eqref{eq:RSQ} then yields
\begin{equation}\label{eq:SQ-low}
\begin{aligned}
 S_{\nu,c}(x)Q_{\nu,c}(x)
 &=d_\nu c^\nu
 \frac{c^\nu a_+(c^2x)a_-(x)-c^{-\nu}a_-(c^2x)a_+(x)}{a_-(x)^2}\\
 &=d_\nu c^\nu
 \frac{\alpha_{\nu,c}+\beta_{\nu,c}x+\chi_{\nu,c}x^2+O(x^3)}
      {1-\eta_\nu x+\sigma_\nu x^2+O(x^3)}.
\end{aligned}
\end{equation}
With $\kappa_{\nu,c}=\frac{1-c^{-2\nu}}{2^{2\nu}\Gamma(\nu)\Gamma(\nu+1)}$ from HKS \cite{HKS21}, expanding the reciprocal denominator in \eqref{eq:SQ-low} and using \eqref{eq:C1j} gives
\begin{equation}\label{eq:C1-low}
 \begin{gathered}
 C_{1,0}=\kappa_{\nu,c}\Gamma(\nu),\qquad
 C_{1,1}=\kappa_{\nu,c}
 \left(\eta_\nu+\frac{\beta_{\nu,c}}{\alpha_{\nu,c}}\right)\Gamma(\nu+1),\\
 C_{1,2}=\kappa_{\nu,c}
 \left(\eta_\nu^2-\sigma_\nu+
 \frac{\beta_{\nu,c}\eta_\nu+\chi_{\nu,c}}{\alpha_{\nu,c}}\right)\Gamma(\nu+2).
 \end{gathered}
\end{equation}
Moreover, \eqref{eq:pure} gives
\begin{equation}\label{eq:C23-low}
 C_{2,0}=\kappa_{\nu,c}\xi_\nu\Gamma(2\nu),\qquad
 C_{3,0}=\kappa_{\nu,c}(\xi_\nu^2-d_\nu^2)\Gamma(3\nu).
\end{equation}
Where they occur separately among the first three terms, the coefficients $C_{1,0}$, $C_{1,1}$, $C_{2,0}$, and $C_{3,0}$ agree with the corresponding coefficients in HKS \cite[Theorem 3.1]{HKS21}. For noninteger $\nu>2$, the third coefficient in their (3.7) agrees with $C_{1,2}$ after replacing their constant $\zeta_{\nu,c}$, defined on p.~513, by
\[
 \chi_{\nu,c}=\zeta_{\nu,c}
 +\frac{c^2\alpha_{\nu,c}}{8(1-\nu^2)}.
\]

Ordering the exponents $k\nu+j$, $k\ge1$, $j\ge0$, gives the first three candidates
\begin{equation}\label{eq:first-three-exponents}
 \begin{array}{c|c}
 0<\nu<1/2,\ \nu\ne1/3 & \nu,\ 2\nu,\ 3\nu,\\[1mm]
 1/2<\nu<1 & \nu,\ 2\nu,\ \nu+1,\\[1mm]
 1<\nu<2,\ \nu\ne3/2 & \nu,\ \nu+1,\ 2\nu,\\[1mm]
 \nu>2 & \nu,\ \nu+1,\ \nu+2.
 \end{array}
\end{equation}
These reproduce the exponent patterns in HKS \cite[Theorem 3.1]{HKS21}, but give the first three nonzero terms only when their coefficients do not vanish. When coefficients vanish, Theorem \ref{th:nonint} allows expansion to the required order; combining equal exponents and discarding zero coefficients then gives the nonzero terms in order.

By Corollary \ref{cor:rational}, $C_{k,j}=0$ for every $j$ when $k\nu\in\N$. Regrouping the remaining terms at $\nu=1/3,1/2,3/2$ gives
\[
\begin{aligned}
 T_{1/3}(t)&=C_{1,0}\rho^{-1/3}+C_{2,0}\rho^{-2/3}
       +(C_{1,1}+C_{4,0})\rho^{-4/3}+o(\rho^{-4/3}),\\
 T_{1/2}(t)&=C_{1,0}\rho^{-1/2}+(C_{1,1}+C_{3,0})\rho^{-3/2}
 +(C_{1,2}+C_{3,1}+C_{5,0})\rho^{-5/2}+o(\rho^{-5/2}),\\
 T_{3/2}(t)&=C_{1,0}\rho^{-3/2}+C_{1,1}\rho^{-5/2}
       +C_{1,2}\rho^{-7/2}+o(\rho^{-7/2}),
\end{aligned}
\]
where each $C_{k,j}=C_{k,j}(\nu,c)$ is evaluated at the corresponding $\nu$. The first two cases agree with HKS \cite[Theorem 3.1(2), (4)]{HKS21}. For $\nu=3/2$, replacing $\zeta_{3/2,c}$ by $\chi_{3/2,c}$ in the third coefficient of HKS \cite[(3.7)]{HKS21} yields $C_{1,2}(3/2,c)$.

\subsection{Coefficient agreement at positive integer indices}\label{subsec:integer-comparison}

In Hamana \cite[Theorem 6.1(2)]{Hamana25}, take $d=2m+2$, $\mu=0$, $|x|=a$, $r=b$, and $A=S_b^{d-1}$, the whole sphere. Then $\rho_t=\rho$ and the corresponding tail is $T_m(t)$. For an integer $J\ge0$, set $N=m(J+1)-1$ and write $n=mj+\ell$, $0\le\ell<m$. The expansion becomes
\[
\begin{aligned}
 T_m(t)&=\sum_{n=0}^{N}\rho^{-(m+n)}\widetilde Q_{m,n}(\log\rho)
 +O\!\left(\rho^{-(m+N+1)}(1+\log\rho)^{J+1}\right),\\
 \widetilde Q_{m,n}(u)&=(2b^2)^{-(m+n)}
       \sum_{k=0}^{j}\eta_{\ell,j,k}^{(2m+2)}u^k.
\end{aligned}
\]
Here $\eta_{\ell,j,k}^{(2m+2)}$ are the corresponding tail coefficients, and the scale factor comes from $t=2b^2\rho$. Since $d_N=J+1$, the cutoff and remainder agree with \eqref{eq:int-tail}.

We prove equality of the coefficient polynomials by induction. For $n=0$, subtracting the two expansions and multiplying by $\rho^m$ gives $Q_{m,0}(\log\rho)-\widetilde Q_{m,0}(\log\rho)=o(1)$ by the estimate below. Since this is a polynomial in $\log\rho$, $Q_{m,0}=\widetilde Q_{m,0}$.

Now fix $n\ge1$, choose $J$ so that $N=m(J+1)-1\ge n$, and assume $Q_{m,r}=\widetilde Q_{m,r}$ for $r<n$. Subtracting the expansions and multiplying by $\rho^{m+n}$ gives
\[
\begin{aligned}
 Q_{m,n}(\log\rho)-\widetilde Q_{m,n}(\log\rho)
 &=-\sum_{r=n+1}^{N}\rho^{-(r-n)}
       \bigl\{Q_{m,r}(\log\rho)-\widetilde Q_{m,r}(\log\rho)\bigr\}\\
 &\quad+O\!\left(\rho^{-(N+1-n)}(1+\log\rho)^{J+1}\right).
\end{aligned}
\]
For $r\le N$, both polynomials have degree at most $\lfloor r/m\rfloor\le J$. Since $r-n\ge1$ in the sum and $N+1-n\ge1$, the right-hand side is $O(\rho^{-1}(1+\log\rho)^{J+1})=o(1)$. A nonzero polynomial in $\log\rho$ cannot tend to zero as $\rho\to\infty$, so $Q_{m,n}=\widetilde Q_{m,n}$. Induction therefore gives equality for every $n\ge0$.

\subsection{All-order coefficient comparison at index zero}\label{subsec:zero-comparison}

Set $\gamma_0=\gamma-2\log2$, so $M=\log\rho-\gamma_0$. In Hamana \cite[Theorem 6.3]{Hamana25}, take $d=2$, $|x|=a$, $r=b$, and $A=S_b^1$, the whole circle. Since $s_b^1(A)=1$ and $\rho_t=\rho$, for every $N\ge0$ we obtain
\begin{equation}\label{eq:hamana-zero}
 \frac{T_0(t)}{2\log c}
 =\sum_{n=0}^N\frac{\alpha_n^{(2)}}{n+1}(\log\rho)^{-n-1}
  +O\bigl((\log\rho)^{-N-2}\bigr).
\end{equation}
Here $\alpha_n^{(2)}$ are the coefficients defined in the proof of \cite[Theorem 5.2, p.~503]{Hamana25}. For $0\le j\le N$, the binomial expansion gives
\[
 M^{-j-1}
 =\sum_{n=j}^{N}\binom nj\gamma_0^{\,n-j}(\log\rho)^{-n-1}
 +O\bigl((\log\rho)^{-N-2}\bigr).
\]
Thus coefficientwise agreement between Theorem \ref{th:zero} and \eqref{eq:hamana-zero} follows if
\begin{equation}\label{eq:zero-coefficient-identity}
 \frac{\alpha_n^{(2)}}{n+1}
 =\sum_{j=0}^n\binom nj\gamma_0^{\,n-j}j!h_j,
 \qquad n\ge0.
\end{equation}
We verify this directly from Hamana's definitions. Following \cite[pp.~497--503]{Hamana25}, put $\xi=2(\log2-\gamma)$ and $\eta=-(\xi+\pi^2/\xi)/4$, and set
\[
 \beta_n^{(2)}=\sum_{q=0}^{\lfloor n/2\rfloor}
       \binom{n-q}{q}\xi^{\,n-q}\eta^q,
 \qquad \lambda_k=\int_0^\infty e^{-y}(\log y)^k\dd y.
\]
The coefficient definition and a binomial identity give
\[
\begin{aligned}
 \alpha_m^{(2)}&=\sum_{n=0}^m
       \binom{m+1}{n+1}(-2)^n\beta_n^{(2)}\lambda_{m-n},\\
 \frac{\alpha_m^{(2)}}{m+1}&=\sum_{n=0}^m
       \binom mn\frac{(-2)^n\beta_n^{(2)}}{n+1}\lambda_{m-n}.
\end{aligned}
\]
The definition of $\beta_n^{(2)}$ gives $\beta_0^{(2)}=1$, $\beta_1^{(2)}=\xi$, and $\beta_n^{(2)}=\xi\beta_{n-1}^{(2)}+\xi\eta\beta_{n-2}^{(2)}$ for $n\ge2$. Since $\xi\eta=-(\xi^2+\pi^2)/4$, the characteristic roots $r_\pm=(\xi\pm i\pi)/2$ yield $\beta_n^{(2)}=(r_+^{\,n+1}-r_-^{\,n+1})/(i\pi)$. Hence, for $|z|<1$,
\[
 \sum_{n=0}^\infty\frac{(-2)^n\beta_n^{(2)}}{(n+1)!}z^n
 =e^{-\xi z}\frac{\sin(\pi z)}{\pi z},
 \qquad \sum_{k=0}^\infty\frac{\lambda_k}{k!}z^k=\Gamma(1+z).
\]
The binomial convolution above and the reflection formula imply
\[
 \sum_{m=0}^\infty\frac{\alpha_m^{(2)}}{m+1}\frac{z^m}{m!}
 =e^{-\xi z}\frac{\sin(\pi z)}{\pi z}\Gamma(1+z)
 =\frac{e^{-\xi z}}{\Gamma(1-z)}
 =e^{\gamma_0z}H_0(z),
\]
where we used $-\xi=\gamma+\gamma_0$ and \eqref{eq:H0}. Comparing coefficients of $z^m$ proves \eqref{eq:zero-coefficient-identity} for every $m\ge0$.

For $n=0,1,2$, this reproduces the coefficient formulas in \cite[Remark 5.9]{Hamana25}. For $n=3$, it gives
\[
 \alpha_3^{(2)}=4\gamma_0^3-2\pi^2\gamma_0-8\zeta(3).
\]
This differs from the displayed formula for $\alpha_3^{(2)}$ in \cite[Remark 5.9]{Hamana25}, but agrees with the value obtained from the coefficient definition in the proof.

\begin{funding}
The author received no funding for this research.
\end{funding}

\section*{Conflicts of interest}
The author declares no conflicts of interest.

\section*{Declaration of AI assistance}
The author used ChatGPT (OpenAI) to assist with proof development, literature review, and manuscript drafting, revision, and translation. The author independently verified all mathematical arguments, calculations, and references and takes full responsibility for the manuscript.

\begin{acknowledgement}
The author is deeply grateful to Professor Yuu Hariya of Tohoku University for his guidance during the author's master's research, in particular for explaining the derivation of the Ismail-type integral representation~\eqref{eq:integral}, and for his valuable advice on the present work.
\end{acknowledgement}

\bibliographystyle{vmsta2-mathphys}
\bibliography{bessel_references}
\end{document}